\documentclass{compositio}

\usepackage[T1]{fontenc}
\usepackage{lmodern}
\usepackage{amsmath,mathrsfs,microtype,booktabs}
\usepackage{cite}
\usepackage[colorlinks=true,allcolors=blue]{hyperref}
\usepackage{amssymb}
\newtheorem{theorem}{Theorem}[section]
\newtheorem{lemma}[theorem]{Lemma}
\newtheorem{proposition}[theorem]{Proposition}
\newtheorem{corollary}[theorem]{Corollary}
\theoremstyle{definition}
\newtheorem{definition}[theorem]{Definition}
\newtheorem{example}[theorem]{Example}
\newcommand{\C}{\mathbb C}
\newcommand{\R}{\mathbb R}
\newcommand{\PP}{\mathbb P}

\newcommand{\red}{\mathrm{red}}

\title[Truncated $H$-defects for   Gauss--Pl\"ucker maps]{Truncated $H$-defects for   Gauss--Pl\"ucker maps of  complete pluriharmonic immersions in $\mathbb R^n$}

\author{Xianjing Dong}
\email{xjdong05@126.com}
\address{School of Mathematical Sciences\\Qufu Normal University\\Qufu, Jining, Shandong, 273165, P. R. China}

\author{Yanda Lv}
\email{lvyanda2000@163.com}
\address{School of Mathematical Sciences\\Qufu Normal University\\Qufu, Jining, Shandong, 273165, P. R. China}

\author{Zuxing Xuan}
\email{zuxingxuan@163.com}
\address{Institute of Fundamental and Interdisciplinary Science\\Beijing Union University\\Beijing, 100101,  P. R. China}

\shortauthors{X.-J. Dong,  Y.-D. Lv and Zuxing Xuan}

\classification{32H30, 53A10 (primary), 30D35, 53C42 (secondary).}
\keywords{$H$-defect, Gauss--Pl\"ucker map, pluriharmonic immersion, minimal surface,  K\"ahler manifold.}

\begin{document}
\raggedbottom

\begin{abstract}

We  establish   the truncated $H$-defect relations for    Gauss--Pl\"ucker maps of   pluriharmonic immersions
 $X\colon M\to\mathbb{R}^{n},$ 
in which  $M$ is a complete K\"ahler   manifold  under   the associated   metric. 
 Such class of immersions includes complete real Kähler minimal immersions and weakly complete harmonic surfaces.
   While  the classical $H$-defect theory was primarily established  for complete  Riemann surfaces, this is the first systematical work to  develop it to the higher-dimensional setting by using a curve-fiber reduction method.
    Our results recover  Fujimoto's four-point theorem and the classical  $H$-defect relations  for  complete immersed minimal surfaces in $\mathbb R^n.$
       We   construct an example  of pluriharmonic immersions attaining our $H$-defect bounds, which demonstrates the sharpness of the main theorems. 
    \end{abstract}

\maketitle

\medskip

\medskip

\tableofcontents

\newpage
\section{Introduction}

\subsection{Motivation and  the main results}

As we know,   Nirenberg's conjecture states that if    the Gauss map of a  complete nonflat  immersed minimal surface in $\R^3$ avoids   a neighborhood  of    the sphere, then this surface reduces to  a 2-plane. The conjecture    
  was  proved by Osserman \cite{Osserman,Osserman1} in 1959.  It was not until 1981,   Xavier \cite{Xavier} confirmed     a  stronger fact  than the conjecture  that 
      the Gauss map can  omit at most six  points of the sphere. 
       Seven year later,         Fujimoto \cite{Fujimoto88} obtained  the  sharp  four-point bound. Subsequently, 
                                                                    he \cite{Fujimoto89}     focused on 
                                                                                                                                                                                                             improvements  by developing  a series   of modified defect relations  rather than directly applying  the classical Nevanlinna theory. 
    In 1990,      
                     Fujimoto \cite{Fujimoto90} further generalized  this theory  to complete
                 immersed minimal surfaces  in $\mathbb R^n,$   who showed     that  the  generalized Gauss map   can omit at most $n(n+1)/2$ hyperplanes in general position     under a nondegeneracy condition,  and examples were later constructed   to verify the  sharpness of this bound. 
          Soon,  Ru  \cite{Ru} removed  the nondegeneracy assumption  from Fujimoto’s theorem,
                     and later he  \cite{Ru1}  considered  the ramified generalized Gauss maps and gave a rigidity criteria: sufficiently many highly-ramified hyperplanes force the surface to be flat.          
                           Recently,    Quang \cite{Quang} gave    a  truncated $H$-defect relation for hypersurfaces in subgeneral position with respect to a projective variety.  For further  details,  see  \cite{Chern, Fujimoto91, Fujimoto01, Mo90, Osserman64, Ru93, Ru97, Ru23}. 
                                                                     More generally, attention has also been paid to 
                                                                the     value distribution of  generalized Gauss maps of   immersed  harmonic 
                                                                 surfaces in $\mathbb R^n.$  
                                                                                          Chen--Liu--Ru \cite{ChenLiuRu} obtained   the hyperplane omission bound for weakly complete immersed  harmonic surfaces, 
                                                                                                   and recently  Liu--Li \cite{LiuLi} gave     
                                                       $H$-defect relations for  truncated hyperplanes in this setting. 
Moreover,  ramification over hyperplanes and  hypersurfaces was   considered  by Liu--Li--Chen \cite{LiuLiChen} and by Lu--Chen \cite{LuChen}, respectively.
While such progress has been made, the existing work treats only 2-surfaces as sources. Comparatively little is understood about the value distribution properties of   the  Gauss-Pl\"ucker maps of pluriharmonic immersions of  higher-dimensional complex manifolds into $\mathbb R^n.$ To bridge this gap, we develop $H$-defect relations for these Gauss--Pl\"ucker maps.  Our formulation unifies two   families   of   immersions: complete real K\"ahler minimal immersions,  and weakly complete harmonic immersions 
with  complex   dimension one.
The novel   technical tool of this  paper is a fiber‑reduction construction established in Lemma \ref{lem:dense-slice}: on the universal covering of the source manifold, we produce a regular complex curve fiber such that the restricted Gauss--Pl\"ucker map possesses precisely the same Zariski closure as the original map, and this fiber admits a complete conformal metric whose universal covering realizes the generalized Gauss map of an auxiliary complete 
conformal minimal immersion. 
By virtue of the monotonicity property of $H$-defects under restriction to complex submanifolds, this construction enables us to transfer the $H$-defect estimate  for the higher-dimensional source entirely to the well‑developed one‑dimensional truncated $H$-defect theory for generalized  Gauss maps of minimal surfaces. Beyond this central dimensional‑reduction device, we extend the current‑based $H$-defect formalism to holomorphic maps from complete K\"ahler manifolds into compact Riemann surfaces,  and establish the $H$-defects of such maps in Theorem \ref{thm:kahler}.

We study truncated  $H$-defect relations of  the Gauss--Pl\"ucker maps of   pluriharmonic immersions $X:M\to\R^n$ from a connected complex manifold of dimension $m.$
Here, the pluriharmonicity means that every component of $X$ is locally the real part of a holomorphic function.
Throughout the paper,   denote by   $J$    the complex structure and by   $g_X:=X^*g_{\R^n}$    the Euclidean induced metric.
Assume that the associated metric $$g:=\frac{g_X+J^*g_X}{2}$$ is complete, in which $(J^*g_X)(v,w)=g_X(Jv,Jw).$
This metric is called the Klotz metric, which is K\"ahler and is induced, up to a constant factor via a holomorphic lift of $X$ on the universal covering.
Completeness of $g_X$ implies  completeness of $g,$ and $g=g_X$ when  $g_X$ is Hermitian.
The Gauss--Pl\"ucker map $G$ represents the $m$-plane $dX(T^{1,0}M)$ for the complex-linear extension of $dX,$ which generalizes  the notion of the generalized Gauss maps,  as defined in Section~\ref{sec42}. 
It is holomorphic and takes values in
$$
 \PP^N=\PP\bigg(\bigwedge^m\C^n\bigg),\ \ \ \ N=\binom{n}{m}-1.
$$
If  $m=1,$ then $N=n-1$ and so the Gauss--Pl\"ucker map $G$ is the usual generalized Gauss map. 
As shown in Section~\ref{sec:plucker},  all  real K\"ahler minimal immersions are pluriharmonic.
For a holomorphic map $f$ into a compact complex manifold and an effective Cartier divisor $D$ with $f(M)\not\subset\operatorname{Supp}D,$  we denote by $(f^*D)^{[\ell]}$  the pullback divisor with coefficients truncated at lever $\ell\geq1.$
The $\ell$-truncated $H$-defect $\delta_f^{H,[\ell]}(D)$ of $f$ for  $D$ is  given   as  $1-\inf\eta$ over $\eta\geq0$ admitting a bounded-above potential $v$ with $$\eta f^*\omega_D+dd^c[v]=[E]$$ in the sense of currents, where $\omega_D=c_1(\mathcal O(D),h_D)$ and $E$ is an effective real divisor of the same support as $f^*D$ with $$E\geq(f^*D)^{[\ell]}.$$
Definition~\ref{def:defect} specifies the local logarithmic form of $v.$ An omitted divisor has $H$-defect one.

For the hypersurface estimate, let $V\subset\PP^N$ be a projective variety of dimension $k$ containing $G(M).$
Write $I_d(V)$ for the space of homogeneous polynomials of degree $d$ modulo those vanishing on $V,$ and $H_V(d)=\dim I_d(V)$ for its Hilbert function. The map $G$ is nondegenerate over $I_d(V),$ if every homogeneous polynomial of degree $d$ vanishing on $G(M)$ already vanishes on $V.$
A family $D_1,\cdots,D_q$ of hypersurfaces is said to be in $l$-subgeneral position with respect to $V,$ where $l\geq k,$ if the supports of any $l+1$ members have empty intersection with $V.$

\begin{theorem}\label{thm:hypersurface}
Let $X:M\to\R^n$ be a pluriharmonic immersion of a connected complex manifold $M$ with complete associated metric $g$  and nonconstant
 Gauss--Pl\"ucker map $G.$
Let $V\subset\PP^N$ be an irreducible projective variety of dimension $k$ containing $G(M).$
Let $D_1,\cdots,D_q$ be hypersurfaces of $\PP^N$ in $l$-subgeneral position with respect to $V$ not containing $G(M).$
If $G$ is nondegenerate over $I_d(V),$ then
\begin{equation}\label{eq:hypersurface}
 \sum_{j=1}^q\delta_G^{H,[s-1]}(D_j)
 \leq\frac{(2l-k+1)s}{k+1}\left(1+\frac{s-1}{2d}\right),
\end{equation}
where 
$$d=\operatorname{lcm}(\deg D_1,\ldots,\deg D_q), \ \ \ \      s=H_V(d).$$
In particular, taking $V=\overline{G(M)}^{\mathrm{Zar}}$ gives the estimate for Gauss--Pl\"ucker images of any positive algebraic dimension.
\end{theorem}

In complex dimension one, with a local parameter $z,$ we have $G=[X_z]$ and $g=2\|X_z\|^2|dz|^2.$
Then, $G$ is just  the usual generalized Gauss map of a harmonic immersion, and the completeness of $g$ is weak completeness with respect to the Klotz metric, up to a constant normalization. 
For a complete conformal minimal surface, the $H$-defect relation \eqref{eq:hypersurface} gives  Quang's estimate with the same truncation \cite[Corollary~1.6]{Quang}. For a weakly complete harmonic surface, our   \eqref{eq:hypersurface}  also follows from Quang's result using  the null lift and the projective inclusion used in Section~\ref{sec:plucker}.
For $m=1,$  if one takes    $V$ to be the linear span of $G(M)$ and $l=n-1,$ then it recovers    the $H$-defect relation of Liu--Li for hyperplanes in general position \cite[Theorem~1.4]{LiuLi}.
Furthermore, for hyperplanes in general position in $\PP^N,$    Corollary~\ref{cor:hyperplane} leads to   a flatness criterion that is independent of the linear span of $G(M)$:   a nonconstant $G$ omits at most $(N+1)(N+2)/2$ such hyperplanes.
In particular, for weakly complete harmonic surfaces in $\R^n,$ this is just the bound $n(n+1)/2$ of Chen--Liu--Ru \cite[Theorem~3.3]{ChenLiuRu}, which
 specializes to Ru's bound for complete conformal minimal surfaces \cite{Ru}.

For the point-divisor estimate, suppose that $Z=\overline{G(M)}^{\mathrm{Zar}}$ is a projective curve.
Let $\nu:Y\to Z$ be the normalization and write $h$ for the genus of $Y$ and $d=\deg\nu^*\mathcal O_Z(1)$ for its Pl\"ucker degree.
A lift $f:M\to Y$ satisfies $G=\nu\circ f.$
For a point $a\in Y$ viewed as a divisor, write $$\delta_f^H(a)=\delta_f^{H,[1]}(a).$$

\begin{theorem}\label{thm:gauss}
Let $X:M\to\R^n$ be a pluriharmonic immersion of a connected complex manifold with complete associated metric $g.$
Suppose the Zariski closure $Z$ of the image of its Gauss--Pl\"ucker map $G$ is a projective curve.
Let $\nu:Y\to Z$ be its normalization, and $h$  the genus of $Y.$ 
Then, $G$ lifts to a holomorphic map $f:M\to Y.$
For every finite set of distinct points $a_1,\cdots,a_q$ of $Y,$ one has  
\begin{equation}\label{eq:main}
 \sum_{j=1}^q\delta_f^H(a_j)\leq d+2-2h, \ \ \ \     d=\deg\nu^*\mathcal O_Z(1).
\end{equation}
\end{theorem}

The geometric contribution $2-2h$ in \eqref{eq:main} is the Euler characteristic of the normalization.
From  Corollary~\ref{cor:omission}, every  branch over an omitted singular point contributes one,  via its corresponding point of $Y$.
For $d=2h-2,$ all point $H$-defects vanish and $f$ is surjective onto $Y.$
Section~\ref{sec:sharpness} gives  examples that attain the bound with prescribed omitted sets, in every source dimension.

For a complete oriented nonflat minimal surface in $\R^3,$ the induced metric gives its conformal structure, in which $X$ is pluriharmonic.
The Gauss--Pl\"ucker map takes values in the smooth null conic $Q_1\subset\PP^2,$ which can be identified with the target of the (spherical) Gauss map.
Here, $d=2$ and $h=0.$ Thus,  \eqref{eq:main} recovers Fujimoto's $H$-defect relation  four and his four-point theorem \cite{Fujimoto88,Fujimoto89}.

\subsection{Organization}

In Section~\ref{sec:defects}, we develop  the  notion   of truncated $H$-defects of holomorphic maps  between  complex manifolds,   and  establish their two fundamental monotonicity properties under covering pull-backs and restrictions to submanifolds, which 
serve as useful   tools throughout the paper; 
In Section~\ref{sec3},  we establish    an $H$-defect relation for  holomorphic maps from complete K\"ahler manifolds into compact Riemann surfaces. 
Theorem~\ref{thm:kahler} is our  higher-dimensional $H$-defect inequality, whose proof relies on reduction  to one-dimensional fibers; 
Section~\ref{sec:plucker} is devoted to pluriharmonic immersions and their Gauss--Pl\"ucker maps. 
We  first review their basic 
geometric properties in Sections~\ref{sec41} and~\ref{sec42},  
 then prove our central technical Lemma~\ref{lem:dense-slice} in Section~\ref{sec43} on the existence of complete regular curve fibers.  Theorems~\ref{thm:hypersurface} and \ref{thm:gauss}  are proved in Sections~\ref{sec44} and~\ref{sec45}, respectively,  together with their geometric corollaries. Section~\ref{sec:sharpness} constructs sharp examples achieving the $H$-defect bounds.

\section{\texorpdfstring{$H$}{H}-defects for divisors}\label{sec:defects}

In this section, we aim to introduce the truncated $H$-defect of holomorphic maps between  complex  manifolds via currents. We compare this definition with the classical one on Riemann surfaces and establish the monotonicity of $H$-defects under  covering pull-backs and restriction to complex submanifolds. These properties provide  basic tools for the $H$-defect estimates in Section~\ref{sec3} and their applications in Section~\ref{sec:plucker}.

Set 
$$d^c=\frac{\sqrt{-1}}{4\pi}\big(\overline\partial-\partial\big) \  \ \    \text{so that} \  \ \   dd^c=\frac{\sqrt{-1}}{2\pi}\partial\bar\partial.$$
For a Hermitian holomorphic line bundle $(L,h_L),$  put $c_1(L,h_L)=-dd^c\log h_L.$ 
We normalize the Fubini--Study form $\omega_{FS}$ as the curvature of the hyperplane  line bundle $\mathcal O(1).$
A Hermitian metric $g$ on the source $M$ induces the metric $h_{K_M}$ on its canonical bundle $K_M.$ 

Let $f:M\to Y$ be a holomorphic map between connected complex manifolds with $Y$ compact.   Let $D$ be an effective Cartier divisor on $Y$ such that $f(M)\not\subset\operatorname{Supp}D.$
Take  a smooth Hermitian metric $h_D$ on $\mathcal O_Y(D)$ and write $\omega_D=c_1(\mathcal O_Y(D),h_D).$
For an  integer $\ell>0,$ the notation $(f^*D)^{[\ell]}$ means that each coefficient of $f^*D$ is replaced by its minimum with $\ell.$

\begin{definition}\label{def:defect}
A number $\eta\geq0$ is admissible for $f,D,\ell,$ if there is a function $v$ bounded above on $M$ such that
\begin{equation}\label{eq:witness}
 \eta f^*\omega_D+dd^c[v]=[E],\ \ \ \ E\geq (f^*D)^{[\ell]},\ \ \ \
 \operatorname{Supp} E=\operatorname{Supp} f^*D
\end{equation}
in the sense of currents. Here, $E$ is an effective real divisor, and locally $v$ is a sum of logarithms of squared absolute values of local equations of the prime components of $E,$ weighted by the corresponding coefficients of $E,$ plus a smooth function.
Then, the $\ell$-truncated $H$-defect of $f$ with respect to $D$ is defined by 
 $$\delta_f^{H,[\ell]}(D)=1-\inf\eta,$$ where the infimum is taken over all admissible coefficients.
\end{definition}

The values of $v$ on $\operatorname{Supp}f^*D$ should be understood to be $-\infty.$
If a change of metric replaces $\omega_D$ by $\omega_D+dd^c\chi$ for a smooth function $\chi$ on $Y,$ then by  replacing $v$ by $v-\eta\chi\circ f$, it   preserves  \eqref{eq:witness}.
The correction is bounded, and the inverse change of metric proves that the set of admissible coefficients is unchanged.
For the canonical section $s_D$ of $\mathcal O_Y(D),$ the Poincar\'e--Lelong formula gives
$$
 dd^c\big[\log\|s_D\circ f\|_{h_D}^2\big]=[f^*D]-f^*\omega_D,
$$
where the norm is taken under the pulled-back metric.
The section norm is bounded above on the compact target, and thus  $\eta=1$ is admissible and $$0\leq\delta_f^{H,[\ell]}(D)\leq1.$$
If $f$ omits the support of $D,$ then $\eta=0$ is admissible with $v=0,$ and the defect equals one.
Let $\mu\geq1$ and suppose that every prime component of the nonempty divisor $f^*D$ has multiplicity at least $\mu.$
Put $\lambda=\min(1,\ell/\mu).$
For each coefficient $n$ in $f^*D,$  $\lambda n\geq\min(\ell,n),$ so multiplying the canonical section identity by $\lambda$ gives
$$
 \delta_f^{H,[\ell]}(D)\geq 1-\lambda=\max(0,1-\ell/\mu).
$$
This lower bound uses the multiplicity along every  prime component, including components that intersect.
When $Y$ is a compact Riemann surface, we  fix a smooth positive form $\omega$ of integral one.
For a point $a\in Y,$ fix  any smooth Hermitian  metric $h_0$ on $\mathcal O_Y(a)$ and write $\omega_0=c_1(\mathcal O_Y(a), h_0).$ 
Since $\omega-\omega_0$ is smooth and has zero integral on $Y,$ the Green-type $dd^c$-equation
$$dd^c\varphi=\omega-\omega_0$$
admits a smooth solution , up to an additive constant. Then, $h=h_0e^{-\varphi}$ is a smooth Hermitian metric on $\mathcal O_Y(a)$ 
with curvature $c_1(\mathcal O_Y(a), h)=\omega.$ 
In this setting,  we write $$\delta_f^H(a)=\delta_f^{H,[1]}(a)$$ and use $\omega_D=\omega$ in \eqref{eq:witness}.
For an open Riemann surface $S,$ the current formulation agrees with Quang's  formulation for hypersurfaces $D$ of degree $d_D$ in projective space when $K=\varnothing$ in \cite[Section~1]{Quang}.
For point divisors on $\PP^1,$ it agrees with Fujimoto's formulation \cite[Definition~1.2]{Fujimoto89}.
Choose $\omega_D=d_D\omega_{FS}$ and a global reduced representation $F$ of $f.$
Such a representation is obtained from the coordinate sections of $f^*\mathcal O(1)$ in a global frame.
Every holomorphic line bundle on an open Riemann surface is trivial, by the Stein property and the vanishing of $H^2(S,\mathbb Z).$
In this representation, $$f^*\omega_{FS}=dd^c\log\|F\|^2.$$
Subtract a constant from $v$ to make $v\leq0$ and set
$$
 U=\frac12\big(v+\eta d_D\log\|F\|^2\big).
$$
Then, $dd^cU=\tfrac12[E]$ and  so $U$ is harmonic off $f^{-1}(\operatorname{Supp}D)$ and subharmonic on $S.$
The inequality $v\leq0$ gives $e^U\leq\|F\|^{\eta d_D}.$
At an inverse image point $x,$ the multiplicity $n=\operatorname{ord}_x(f^*D)$ is taken at $x$ in the logarithmic limit condition, as seen  in the proof in \cite[Section~4]{Quang}.
In a local coordinate $t$ vanishing at $x,$ we have $U=c\log|t|+u_0$ with $c\geq\min(\ell,n)$ and $u_0$ harmonic through $x.$
Thus,  $U-\min(\ell,n)\log|t|$ has a finite limit if $c=\min(\ell,n),$ and tends to $-\infty$ otherwise.
Conversely, the growth inequality gives $$v=2U-\eta d_D\log\|F\|^2\leq0.$$
Apply  the logarithmic limit condition, it gives an upper bound near $t=0$ for the harmonic function $U-\min(\ell,n)\log|t|.$
By the isolated singularity theorem, $U-\min(\ell,n)\log|t|$ is a nonnegative multiple of $\log|t|$ plus a function harmonic across $t=0.$
Consequently, the coefficient there in $dd^cv+\eta f^*\omega_D$ is at least $\min(\ell,n),$ and is zero off the inverse image divisor.
This recovers \eqref{eq:witness}.
Replacing $F$ by $\lambda F$ for a nowhere vanishing holomorphic function $\lambda$ changes $U$ by $\eta d_D\log|\lambda|$ and leaves $v$ fixed.

An unramified holomorphic covering $\tau:\widetilde M\to M$ pulls back the admissible data with the same coefficient and preserves  local multiplicities.
In particular,  we have $$\delta_f^{H,[\ell]}(D)\leq\delta_{f\circ\tau}^{H,[\ell]}(D).$$
Let $i:C\hookrightarrow M$ be a connected one-dimensional complex submanifold with $f(C)\not\subset\operatorname{Supp} D.$
At an inverse image point of $D$ in $C,$ write locally $$f^*D=\sum n_j\,\{s_j=0\},$$ where $s_j$ are reduced equations of the prime components there.
The restriction of $s_j$ to $C$ has finite order $e_j\geq1.$
If $c_j$ is the coefficient of $E$ on $\{s_j=0\},$ then
$$
 \sum_j c_j e_j\geq\sum_j\min(\ell,n_j)e_j
                 \geq\min\left(\ell, \   \sum_j n_j e_j\right).
$$
For the last inequality, if one $n_j$ is at least $\ell$ its term already suffices, and otherwise the middle sum equals $\sum_j n_j e_j.$
In a parameter $t$ on $C$ vanishing at the inverse image point, write $s_j|_C=t^{e_j}\gamma_j,$ with $\gamma_j$ a holomorphic unit.
Thus, $v|_C$ is a smooth function plus $(\sum_j c_j e_j)\log|t|^2,$ and $dd^c$ of the logarithm gives a point mass of precisely this coefficient.
The smooth part of $\eta(f|_C)^*\omega_D+dd^c(v|_C)$ vanishes off the discrete pullback divisor by \eqref{eq:witness}, hence everywhere by continuity.
Since $v|_C$ remains bounded above, each ambient admissible coefficient is admissible on $C.$
Take the infimum in the two definitions, it  gives
\begin{equation}\label{eq:restriction}
 \delta_f^{H,[\ell]}(D)\leq\delta_{f|_C}^{H,[\ell]}(D).
\end{equation}

\section{$H$-defect relations  of holomorphic maps}\label{sec3}

In this section, our  main  purpose   is to prove  the following Theorem~\ref{thm:kahler}. The theorem  establishes  a quantitative  upper bound for the  total $H$-defects of holomorphic maps from  complete Kähler manifolds into compact Riemann surfaces, which  plays an important role in proving Theorems~\ref{thm:hypersurface} and \ref{thm:gauss}. 
\begin{theorem}\label{thm:kahler}
Let $(M,g)$ be a connected complete K\"ahler manifold of complex dimension $m,$ and $Y$  a compact connected Riemann surface of genus $h.$  Let $f:M\to Y$ be a holomorphic map. 
Fix a smooth positive form $\omega$ of integral one on $Y,$ and equip $K_M$ with the metric induced by $g.$
Let $p=(p_1,\cdots, p_{m-1}):M\to\C^{m-1}$ be a holomorphic map,  and $C$ a connected component of a nonempty regular fiber of $p.$
Assume that $f|_C$ is nonconstant and 
\begin{equation}\label{eq:canonical}
 c_1(K_M,h_{K_M})=\rho f^*\omega+dd^c u
\end{equation}
for some $\rho\in\R$ and a smooth real function $u$ on $M.$
Suppose $e^u\|dp_1\wedge\cdots\wedge dp_{m-1}\|_g^2$ is bounded above on $C.$
For $m=1,$ take $p$ to be the map to a point and the empty wedge to have norm one.
Then for any finite set of distinct points $a_1,\ldots,a_q$ of $Y,$ one has
\begin{equation}\label{eq:general}
 \sum_{j=1}^q\delta_f^H(a_j)\leq \rho+2-2h.
\end{equation}
\end{theorem}

The metric hypothesis $(\ref{eq:canonical})$ holds  if $u$ and the norm of the exterior differential of $p$ are  bounded above on $C.$
Here, the fiber $C$ may be compact or noncompact.
The proof of the theorem treats the compact case by   Riemann--Hurwitz formula and the noncompact case by Fujimoto's $H$-defect relation.

\subsection{Preliminary results}

Let $S$ be  an open  Riemann surface. For a smooth  conformal metric $ds^2=\lambda^2|dz|^2$ on $S,$ we write $\mathcal K_{ds^2}=dd^c\log\lambda^2$ for the Chern form of the canonical bundle.
In the following, we  use Fujimoto's theorem to treat holomorphic maps from open Riemann surfaces into $\PP^1.$

\begin{lemma}\label{lem:sphere}
Let $S$ be an open Riemann surface with a complete conformal metric $ds^2,$ and let $F:S\to\PP^1$ be a nonconstant holomorphic map.
If $\mathcal K_{ds^2}=\rho F^*\omega_{FS}+dd^c v$ with $\rho\in\R$ and $v$ smooth and bounded above, then for any finite set $B\subset\PP^1$  
\begin{equation}\label{eq:sphere}
 \sum_{b\in B}\delta_F^H(b)\leq 2+\rho.
\end{equation}
\end{lemma}

\begin{proof}
If $ds^2=\lambda^2|dz|^2,$ then  the logarithm of the squared conformal factor for $e^{-v}ds^2$ is $\log\lambda^2-v,$
and so  the new canonical Chern form is  $\rho F^*\omega_{FS}.$
The upper bound on $v$ makes $e^{-v}ds^2$ dominate a fixed positive multiple of $ds^2,$ thus the new metric is complete.
The universal covering with its lifted metric is complete since the covering is a local isometry.
Admissible data pull back as well, so the lifted defects bound the original ones from above.
By the  uniformization,  the covering  of the open surface $S$ is either $\C$ or the unit disk.
Use the notation $F$ for the lifted map in these two cases.
Write $K$ and $dA$ for the Gauss curvature and area form of the lifted metric after rescaling.
With our normalization, its canonical Chern form is $-K\,dA/(2\pi)$, and so $K\geq0$ when $\rho\leq0.$
In that case,  the covering  must be $\C.$
Indeed, on the unit disk,  the real part of the disk coordinate plus two would be a positive nonconstant harmonic function for the lifted metric, contrary to Yau's Liouville theorem \cite{YauHarmonic}.

If the covering  is $\C,$ we choose the origin off the preimages of all  points of $B.$
For an admissible pair $(\eta,v_b)$, Jensen's formula applied to \eqref{eq:witness} gives
$$
 \overline N_F(r,b)\leq \eta T_F(r)
 +\frac12\left(\frac{1}{2\pi}\int_0^{2\pi}v_b(re^{i\theta})\,d\theta-v_b(0)\right)
 \leq \eta T_F(r)+O(1), 
$$
where  $$T_F(r)=\int_1^r\frac{dt}{t}\int_{|z|<t}F^*\omega_{FS}$$ and $\overline N_F(r,b)$ is defined as  the same integral with $F^*\omega_{FS}$ replaced by the reduced pullback divisor of $b.$
Since $F$ is nonconstant, the integral of $F^*\omega_{FS}$ over some fixed disk is positive and $T_F(r)\to\infty$ as $r\to\infty.$
Dividing by $T_F(r)$ and taking the upper limit shows that each admissible $\eta$ is at least $$\limsup_{r\to\infty}\frac{\overline N_F(r,b)}{T_F(r)}.$$
So, the $H$-defect is at most the classical defect truncated at one.
If $\rho\geq0,$ then the classical defect relation \cite[Section~1]{Fujimoto89} on $\C$ gives the bound two, which yields  \eqref{eq:sphere}.
If $\rho<0,$ then the Cohn--Vossen inequality  \cite{CohnVossen} on the complete plane gives $\int_{\C}K\,dA\leq2\pi$.
The curvature identity therefore gives
$$
 -\rho\int_{\C}F^*\omega_{FS}=\frac{1}{2\pi}\int_{\C}K\,dA\leq1.
$$
Finite spherical area implies that $F$ extends meromorphically across infinity.
Indeed, an essential singularity there would give infinitely many preimages for all but at most two values 
by the great Picard's theorem,  contradicting  the  finiteness of the area by the area formula.
Let $\overline F:\PP^1\to\PP^1$ be the extension, of degree $e.$
Then $$\int_{\C}F^*\omega_{FS}=e,$$
which yields that  $-\rho e\leq1.$
For $b\in\PP^1,$ put $k_b=\#(\overline F^{-1}(b)\cap\C).$
Then  $$\overline N_F(r,b)=k_b\log r+O(1), \ \ \ \     T_F(r)=e\log r+O(1).$$
The latter follows since the mass of the smooth form $\overline F^*\omega_{FS}$ outside $|z|<r$ is $O(r^{-2}).$
The Jensen comparison gives $\delta_F^H(b)\leq 1-k_b/e.$
For the complete fibers on $\PP^1,$ the sum of $e-\#\overline F^{-1}(b)$ over all values is $2e-2$ using Riemann--Hurwitz formula.
Removing the point at infinity adds one to the sum, at its image.
Thus
$$
 \sum_{b\in B}\delta_F^H(b)\leq\frac{2e-1}{e}
 \leq 2+\rho.
$$
Suppose the covering is the unit disk.
In this case, we have $\rho>0$ due to the preceding argument.
We notice   that Fujimoto's comparison uses $-\operatorname{Ric}$ of the conformal metric, which is our canonical Chern form, see \cite[Definition~4.4]{Fujimoto91}.
The equality $-\operatorname{Ric}=\rho F^*\omega_{FS}$ on the whole disk gives $H$-order at most $\rho$ due to  \cite[Definition~5.7]{Fujimoto91}, with constant comparison function one and zero comparison divisor.
We also compare our global defect with Fujimoto's modified defect.
We may use positive admissible coefficients in the infimum, since convex combinations with the canonical-section data for $\eta=1$ preserve \eqref{eq:witness}.
If $\eta>0$ is admissible with potential $v_b$ and divisor $D$ in \eqref{eq:witness}, we multiply the identity by $1+\epsilon$ with $\epsilon>0.$
Then, the  effective divisor $(1+\epsilon)D-(F^*b)_{\red}$ has coefficients at least $\epsilon$ on its support, and 
the function $\exp((1+\epsilon)v_b/2)$ is bounded, with the mild singularities required in the definition of the current comparison in \cite[Section 4]{Fujimoto91}.
So,  $(1+\epsilon)\eta$ is admissible in Fujimoto's comparison on the whole disk.
Take the infimum and  then let $\epsilon\downarrow0,$  we show that Fujimoto's modified defect, which permits the comparison outside a compact set, dominates the global defect here.
The unit disk satisfies the source hypothesis of \cite[Theorem~5.9]{Fujimoto91}.
Indeed, on a compact Riemann surface with finitely many points removed, 
every bounded holomorphic function extends across the punctures and is constant, whereas the disk coordinate is bounded and nonconstant.
Distinct points of $\PP^1$ are in general position and the weights are one.
For three or more points, Fujimoto's bound is therefore $2+\rho_F\leq2+\rho,$ where $\rho_F$ is the $H$-order of $F.$
For at most two points the individual bound one suffices.
\end{proof}

\begin{proposition}\label{prop:curve}
Let $S$ be a connected Riemann surface with a complete conformal metric $ds^2,$ and let $f:S\to Y$ be a nonconstant holomorphic map to a compact Riemann surface of genus $h.$
Fix a smooth positive form $\omega$ on $Y$ of integral one.
If $\mathcal K_{ds^2}=\rho f^*\omega+dd^c u$ for some $\rho\in\R$ and a smooth real function $u$ bounded above, then \eqref{eq:general} holds for every finite set of distinct points of $Y.$
\end{proposition}

\begin{proof}
Suppose first that $S$ is compact, of genus $h_S.$
The map $f$ is surjective and finite, of degree $n.$
At every $a\in Y,$ integration of \eqref{eq:witness} shows that $\eta n=\deg E\geq\#f^{-1}(a),$ due to $$\int_S dd^c v=0, \ \ \ \    \int_S f^*\omega=n.$$
This lower bound for $\eta$ can be  attained.
Indeed, we  can equip the line bundle $\mathcal O_S((f^*a)_{\red})$ with a smooth  Hermitian metric of curvature $(\#f^{-1}(a)/n)f^*\omega.$
The existence of this metric is immediate  by solving the Green-type    $dd^c$-equation, since the prescribed curvature integrates to the degree of the line bundle.
The logarithm of the squared norm of its canonical section gives the required potential.
Thus
$$
 \delta_f^H(a)=1-\frac{\#f^{-1}(a)}n.
$$
Denote by  $e_x(f)$  the local degree of $f$ at $x.$
For each $a,$ the quantity $n-\#f^{-1}(a)$ equals  the sum of $e_x(f)-1$ over the fiber of $a.$
It follows  from  Riemann--Hurwitz formula that every finite sum of defects is at most $(2h_S-2)/n+2-2h.$
Integrating the curvature identity over $S,$ we obtain  $2h_S-2=\rho n.$ 
This proves \eqref{eq:general} in the compact case.

Next, we  assume that $S$ is noncompact.
Choose a nonconstant holomorphic map $\pi:Y\to\PP^1$ of degree $e,$ which exists by Riemann--Roch theorem.  
Put $F=\pi\circ f.$
There is a smooth function $\psi$ on $Y$ with
$$
 e\omega-\pi^*\omega_{FS}=dd^c\psi.
$$
Pullback by $f$ and substitution in the curvature identity give
$$
 \mathcal K_{ds^2}=\frac{\rho}{e}F^*\omega_{FS}
     +dd^c\left(u+\frac{\rho}{e}\psi\circ f\right).
$$
The new potential is bounded above since $\psi$ is smooth on the compact target $Y,$ and so 
Lemma~\ref{lem:sphere}  applies with coefficient $\rho/e.$
We compare the defects at a point $b\in\PP^1.$
For each $a\in\pi^{-1}(b),$ choose an admissible coefficient $\eta_a$ with potential $v_a$ in \eqref{eq:witness}.
The fibers over the distinct $a\in\pi^{-1}(b)$ are disjoint.
If $e_a(\pi)$ denotes local degree, then $$F^*b=\sum_{a\in\pi^{-1}(b)}e_a(\pi)f^*a.$$
A prime component can occur in only one of the divisors $f^*a,$ so reduction gives $$(F^*b)_{\red}=\sum_{a\in\pi^{-1}(b)}(f^*a)_{\red}.$$
The ramification indices will enter via Riemann--Hurwitz formula after  defect comparison.
Set $$\eta=e^{-1}\sum_{a\in\pi^{-1}(b)}\eta_a.$$
If $D_a$ is the divisor in the admissible identity at $a,$ summation gives
$$
 \eta F^*\omega_{FS}+dd^c\Bigg(\sum_{a\in\pi^{-1}(b)}v_a+\eta\psi\circ f\Bigg)
 =\Bigg[\sum_{a\in\pi^{-1}(b)}D_a\Bigg].
$$
The term $\eta\psi\circ f$ is bounded, and the divisor on the right dominates $(F^*b)_{\red}.$
The support of that divisor is $$\bigcup_{a\in\pi^{-1}(b)}\operatorname{Supp}(f^*a)=\operatorname{Supp}(F^*b),$$ and the sum of the potentials retains the required local logarithmic form.
This supplies admissible data for $F$ with coefficient $\eta.$
Taking infima gives
\begin{equation}\label{eq:finite-projection}
 e\,\delta_F^H(b)\geq e-\#\pi^{-1}(b)+\sum_{a\in\pi^{-1}(b)}\delta_f^H(a).
\end{equation}
Since the local degrees in each fiber sum to $e,$ we have $$e-\#\pi^{-1}(b)=\sum_{a\in\pi^{-1}(b)}(e_a(\pi)-1).$$
This term records the ramification of the auxiliary map $\pi,$ and its sum over the branch values is determined by the degree $e$ and  genus $h.$
Let $B\subset\PP^1$ be a finite set containing all branch values of $\pi$ and all points $\pi(a_j).$
By Riemann--Hurwitz formula 
$$
 \sum_{b\in B}\bigl(e-\#\pi^{-1}(b)\bigr)=2e+2h-2.
$$
Summing \eqref{eq:finite-projection} and using the nonnegativity of the $H$-defects, we obtain from Lemma~\ref{lem:sphere}
$$
 2e+2h-2+\sum_j\delta_f^H(a_j)
 \leq e\sum_{b\in B}\delta_F^H(b)\leq 2e+\rho.
$$
This proves the assertion.
\end{proof}

For a noncompact source and $\rho\geq0,$ a related estimate follows from the non-integrated defect relation of Cai--Ru--Yang \cite[Theorem~1.3]{CaiRuYang}.
For $D=a_1+\cdots+a_q$ on $Y,$  take a divisor $A$ of degree one,   the twisting bundle $L=K_Y,$ 
as well as  the  1-jet differential of weight one given by the identity section of $\Omega_Y^1\otimes K_Y^{-1}.$
It vanishes on tangent jets of every point divisor, and its evaluation along a nonconstant $f$ is nonzero at a regular point.
The ampleness hypothesis for $K_Y(D)$ holds when $q+2h-2>0.$
By   solving the Green-type   $dd^c$-equation,  one can take  Hermitian metrics on $\mathcal O_Y(A)$ and $K_Y$ with curvature forms $\omega$ and $(2h-2)\omega,$ respectively, 
then the curvature hypothesis in Proposition~\ref{prop:curve}  gives the growth condition of \cite{CaiRuYang} with  bounded function $e^{u/2}.$
Since $t\omega+(2h-2)\omega$ is positive exactly when $t>2-2h,$ the comparison constant for $A$ and $K_Y$ equals  $2-2h,$ and their bound is $2-2h+2\rho.$
We choose the metric on every  $\mathcal O_Y(a_j)$ with curvature $\omega$ as well.
Then, an admissible potential $v$ in \eqref{eq:witness} with $\eta\leq1$ can give an admissible function $e^{v/2}$ in their current inequality with coefficient $1-\eta$ for the defect.
So,  their non-integrated point $H$-defect dominates $\delta_f^H,$ and the bound $2-2h+2\rho$ also applies to the sum of $H$-defects.
When $q+2h-2\leq0,$ that bound follows from $\delta_f^H\leq1.$
The coefficient of $\rho$ in Proposition~\ref{prop:curve} comes from the modified defect estimate in Lemma~\ref{lem:sphere}.

\subsection{Proof of Theorem~{\rm\ref{thm:kahler}} and consequences}

We shall  begin the proof of Theorem~{\rm\ref{thm:kahler}}. As a preliminary step, we established the corresponding one-dimensional total $H$-defect   estimate in Proposition~\ref{prop:curve}. This proposition serves as the key analytic tool  for the proof; in Section~\ref{sec:plucker}, it will be also applied, via the curve-fiber reduction in Lemma~\ref{lem:dense-slice}, to derive Theorems~\ref{thm:hypersurface} and \ref{thm:gauss}. 

\begin{proof}[Proof of Theorem~{\rm\ref{thm:kahler}}]
It is known  that the fiber of $p$ is closed in $M$ and is an embedded complex submanifold near each point of that fiber, since the value is regular.
Its connected components are closed in $M.$
It follows that $C$ with its induced metric is complete.
Indeed, a Cauchy sequence for the induced distance is a Cauchy sequence in $M$ and converges to a point of $C.$
Local submanifold coordinates then give convergence in the induced distance.
Along $C,$ let $\Theta=dp_1\wedge\cdots\wedge dp_{m-1}$ and $J_p=\|\Theta\|_g.$
The conormal sequence is
$$
 0\longrightarrow N_C^*\longrightarrow\Omega_M^1|_C\longrightarrow\Omega_C^1\longrightarrow0.
$$
The $dp_j$ form a holomorphic frame of $N_C^*,$ so $\Theta$ trivializes its determinant.
Taking determinants gives a holomorphic isomorphism $K_C\to K_M|_C$ that sends $\alpha$ to $\widehat\alpha\wedge\Theta,$ in which 
 $\widehat\alpha$ is any local holomorphic lift of $\alpha.$
Note that two lifts differ by a conormal form, whose wedge with $\Theta$ vanishes.

To compute the transferred metric, we take an orthogonal lift at the point of evaluation.
The Hermitian Gram matrix for $\widehat\alpha,dp_1,\ldots,dp_{m-1}$ is block diagonal at that point.
So, its determinant gives
$$
 \|\widehat\alpha\wedge\Theta\|_{h_{K_M}}^2
 =\|\alpha\|_{h_{K_C,g|_C}}^2 J_p^2.
$$
In a local parameter $t,$ if $ds_{g|_C}^2=\lambda_C^2|dt|^2,$ then $g^{\C}(\partial_t,\partial_{\bar t})=\lambda_C^2/2$ and the squared canonical norm of $dt$ is $2/\lambda_C^2.$
After transfer the squared norm becomes $2J_p^2/\lambda_C^2.$ Therefore, 
the conformal metric associated with the transferred canonical metric is  $d\sigma^2=ds_{g|_C}^2/J_p^2.$  
Its  canonical Chern form is $c_1(K_M,h_{K_M})|_C,$ since the isomorphism of canonical bundles used in the transfer is holomorphic.
The metric
$$
 ds_*^2=e^{-u|_C}\,d\sigma^2
       =\frac{ds_{g|_C}^2}{e^{u|_C}\|\Theta\|_g^2}
$$
dominates a positive constant multiple of the complete induced metric, by hypothesis.
It follows that $ds_*^2$ is complete.
Multiplying a conformal metric by $e^{-u|_C}$ subtracts $dd^c(u|_C)$ from its canonical Chern form.
By \eqref{eq:canonical}, the canonical Chern form of $ds_*^2$ is therefore $\rho(f|_C)^*\omega.$
Proposition~\ref{prop:curve} bounds the defects of $f|_C$ for this complete metric.
Inequality \eqref{eq:restriction} then bounds the defects on $M$ by the same quantity.
\end{proof}

The comparison \eqref{eq:finite-projection} also holds when the source has higher dimension.
Its proof only uses  \eqref{eq:witness} and the disjointness of the distinct point fibers of $f.$
This gives a consequence of equality in \eqref{eq:general}.

\begin{corollary}\label{cor:projection-equality}
Under the hypotheses of Theorem~\ref{thm:kahler}, suppose there is a finite subset $A\subset Y$ with $$\sum_{a\in A}\delta_f^H(a)=\rho+2-2h.$$
If $\pi:Y\to\PP^1$ is a nonconstant holomorphic map of degree $e,$ then for every $b\in\PP^1$
\begin{equation}\label{eq:projected-equality}
 \delta_{\pi\circ f}^H(b)=
 1-\frac{\#\pi^{-1}(b)}{e}
 +\frac1e\sum_{a\in\pi^{-1}(b)}\delta_f^H(a).
\end{equation}
\end{corollary}

\begin{proof}
The map $\pi\circ f$ satisfies Theorem~\ref{thm:kahler} with target $\PP^1$ and coefficient $\rho/e.$
Indeed, its new potential is $u+(\rho/e)\psi\circ f,$ with $\psi$ as in the proof of Proposition~\ref{prop:curve}, so the required bound on $C$ is preserved.
Given any $b\in\PP^1,$ choose a finite set $B\subset\PP^1$ containing $b,$ all branch values of $\pi$ and $\pi(A).$
Summing the right-hand side of \eqref{eq:finite-projection} over $B$ and applying  Riemann--Hurwitz formula and nonnegativity, it gives 
$$2e+2h-2+(\rho+2-2h)=2e+\rho.$$
On the left-hand side, the defect bound for $\pi\circ f$ gives the upper bound $2e+\rho.$
Thus, the sum of the nonnegative differences in \eqref{eq:finite-projection} is zero.
The difference at $b$ is zero, which proves \eqref{eq:projected-equality}.
\end{proof}

\section{Gauss--Pl\"ucker maps of pluriharmonic immersions}\label{sec:plucker}

In this section, we apply the total  $H$-defect estimate established in Theorem~\ref{thm:kahler}  to pluriharmonic immersions. The key step is the curve-fiber reduction in Lemma~\ref{lem:dense-slice}, which produces a complete complex curve whose restricted Gauss–Plücker map has the same Zariski closure as the original one. Combining this reduction with the monotonicity of $H$-defects under submanifold restriction, we derive Theorem~\ref{thm:hypersurface}. When the Gauss--Pl\"ucker image is a projective curve, the one-dimensional estimate yields the explicit pointwise bound in Theorem~\ref{thm:gauss}. We finally construct examples showing that this bound is sharp.

\subsection{Pluriharmonic immersions}\label{sec41}

Let $X:M\to\R^n$ be a smooth immersion of a real $2m$-dimensional manifold.
Denote $g_X=X^*g_{\R^n}$ for its induced metric. We say that  $X$ is complete if $g_X$ is complete.
The second fundamental form $\alpha$ is the normal component of the ambient derivative of tangent vector fields.
The mean curvature vector is $\mathbf H=(2m)^{-1}\operatorname{tr}_{g_X}\alpha,$ and $X$ is minimal if $\mathbf H=0.$
In a local $g_X$-orthonormal frame, the tangential term in the trace of the ambient second derivative of $X$ cancels the Levi--Civita term in the Laplacian.
Thus,  $\Delta_{g_X}X=2m\mathbf H$ for $\Delta_{g_X}=\operatorname{div}_{g_X}\circ\operatorname{grad}_{g_X}.$

Suppose now that $M$ is a complex manifold with complex structure $J.$
Then, we say  that $X$ is  pluriharmonic  if $X_{z_i\bar z_j}=0$ for all $i,j$ in local holomorphic coordinates.
When $X$ is  pluriharmonic, $2\partial X$ is a closed holomorphic $\C^n$-valued 1-form, 
and  $X$ is locally the real part of a holomorphic map due to $2\operatorname{Re}\partial X=dX.$
For an oriented minimal surface, the mean curvature formula gives $\Delta_{g_X}X=0.$
In an isothermal coordinate $z$ for the induced metric, this is equivalent to $X_{z\bar z}=0.$

A real K\"ahler minimal immersion is a minimal immersion whose induced metric is K\"ahler for $J.$
It is pluriharmonic \cite[p.~186]{FT}, as can be seen directly from the Gauss equation.
Extend $\alpha$ and the normal inner product complex bilinearly and take a unitary frame $e_1,\cdots,e_m$ of type $(1,0).$
The K\"ahler curvature has $R(e_i,e_j)=0,$ so the Euclidean Gauss equation gives
 $$\langle\alpha(e_i,\bar e_i),\ \alpha(e_j,\bar e_j)\rangle
 =\langle\alpha(e_i,\bar e_j),\ \alpha(e_j,\bar e_i)\rangle\\
 =\|\alpha(e_i,\bar e_j)\|^2.$$
The last norm is Hermitian since $\alpha(e_j,\bar e_i)=\overline{\alpha(e_i,\bar e_j)},$ and 
the sum of the vectors $\alpha(e_i,\bar e_i)$ is half of the real trace of $\alpha.$
Thus,  minimality gives
$$
 \sum_{i,j}\|\alpha(e_i,\bar e_j)\|^2
 =\Big\|\sum_i\alpha(e_i,\bar e_i)\Big\|^2=0.
$$
In K\"ahler coordinates,  the mixed Christoffel symbols vanish.
So, the Gauss formula then gives $X_{z_i\bar z_j}=\alpha(\partial_{z_i},\partial_{\bar z_j})=0.$

Let    $X: M\to\mathbb R^n$ be a  pluriharmonic immersion,  and $\tau:\widetilde M\to M$  the universal covering.
 Let us  choose a primitive $F:\widetilde M\to\C^n$ of $\tau^*(2\partial X)$ and 
choose  the real part of the additive constant so that $\operatorname{Re}F=X\circ\tau.$
We use the same notation for pulled-back tensors.
For a real tangent vector $v,$ one has
$$
 dF(v)=dX(v)-i\,dX(Jv),\ \ \ \ \|dF(v)\|^2=g_X(v,v)+g_X(Jv,Jv).
$$
Thus, $F$ is a holomorphic immersion, and the metric
\begin{equation}\label{eq:associated-metric}
 g(v,w)=\tfrac12\bigl(g_X(v,w)+g_X(Jv,Jw)\bigr)
\end{equation}
is K\"ahler, since  it is one half of the pullback Euclidean metric of $F$ on the covering. 
It is complete if $X$ is complete, by $g\geq g_X/2,$ and its lift to $\widetilde M$ is complete.
Every fixed affine linear function of $F$ has bounded differential in the lifted metric $g$ since $\|dF(v)\|^2=2g(v,v).$
When $g_X$ is Hermitian,  we have $g=g_X.$
The metrics can differ even for a minimal immersion.
For example, the product of a complete conformal minimal immersion $X_0$ with $w\mapsto(2\operatorname{Re}w,\operatorname{Im}w)$ is complete, minimal, and pluriharmonic for the product complex structure.
On the Euclidean factor its induced metric is $4\,d(\operatorname{Re}w)^2+d(\operatorname{Im}w)^2,$ which is non-Hermitian for the standard complex structure.

Completeness of $g$ is strictly weaker than completeness of $g_X$ for a  pluriharmonic immersion.
For example, on $\C$ with $z=x+iy,$ take the real part of the holomorphic map $(z,e^{iz},ie^{iz}).$
This gives a pluriharmonic immersion with
$$
 g_X=(1+e^{-2y})\,dx^2+e^{-2y}\,dy^2,\ \ \ \
 g=(\tfrac12+e^{-2y})\,|dz|^2.
$$
The path $z=iy$ with $y\geq0,$ has finite $g_X$-length, whereas $g$ dominates half the Euclidean metric and is complete.

\subsection{Gauss--Pl\"ucker maps}\label{sec42}

Write $$B(v,w)=\sum_{j=1}^n v_jw_j$$ for the complex bilinear Euclidean form on $\C^n.$
On the covering,  the Gauss--Pl\"ucker map is
$$
 \widetilde G=[F_{z_1}\wedge\cdots\wedge F_{z_m}]
       \in\PP\Big(\bigwedge^m\C^n\Big)
$$
in local holomorphic coordinates.
This  wedge is nonzero due to that  $F$ is an immersion.
A change of coordinates multiplies the exterior product by a nonvanishing Jacobian determinant, and deck transformations preserve $dF=\tau^*(2\partial X).$
Thus, $\widetilde G$ descends to the holomorphic map $G$ on $M$ that represents $dX(T^{1,0}M)$ under the Pl\"ucker embedding.
Here, $dX$ is extended complex linearly.
Its restriction to the complexified real tangent space is injective.
Hence, the sum of $dX(T^{1,0}M)$ and its conjugate is  direct and equals the complexification of the real tangent plane of the immersion.

Conversely, we let $X$ be a smooth real immersion of a complex manifold $M$ and suppose that its Gauss--Pl\"ucker map is holomorphic.
Since the Pl\"ucker embedding is holomorphic, the planes $S_x=dX_x(T^{1,0}_xM)$ then form a holomorphic subbundle of the trivial bundle with fiber $\C^n.$
Write $X_{z_i}$ in a local holomorphic frame of this subbundle with smooth coefficients.
Differentiation in $\bar z_j$ shows that $X_{z_i\bar z_j}$ takes values in $S_x.$
Since $X$ is real, $X_{z_i\bar z_j}=\overline{X_{z_j\bar z_i}},$ so this vector also lies in $\overline{S_x}.$
The immersion gives $S_x\cap\overline{S_x}=\{0\},$ hence all mixed derivatives vanish and $X$ is pluriharmonic.

If $G$ is constant, then the real tangent plane is fixed and $X(M)$ is contained in a translate of that plane.
The real-part map on the fixed complex plane $S$ is injective, since $\operatorname{Re}\xi=0$ for $\xi\in S$ would follow $\xi=-\bar\xi\in S\cap\overline S.$
As a result,  there is $c>0$ such that $\|\operatorname{Re}\xi\|^2\geq c\|\xi\|^2$ for all $\xi\in S.$
Applying this to $dF(v)\in S$ gives $g_X(v,v)\geq 2c\,g(v,v).$
If $g$ is complete, then $g_X$ is complete as well.
The fixed tangent plane makes the second fundamental form zero, so $X$ sends each geodesic to a straight line in the affine plane.
Since the completeness allows the geodesics through a fixed source point to run for all time,  the image is the whole affine plane.

Set $g_{i\bar j}=g^\C(\partial_{z_i},\partial_{\bar z_j}),$ in which  $g^\C$ is the complex bilinear extension of $g.$
Because  $g=F^*g_{\C^n}/2$ on the covering, the Hermitian inner product of $F_{z_i}$ and $F_{z_j}$ is $4g_{i\bar j}.$
In fact, for the real Euclidean metric of $\C^n,$ the Hermitian inner product on complex coordinate vectors is twice the pairing with the conjugate vector under its complex bilinear extension.
The Gram determinant formula thus gives
$$
 \|F_{z_1}\wedge\cdots\wedge F_{z_m}\|^2=4^m\det(g_{i\bar j}).
$$
In the frame $dz_1\wedge\cdots\wedge dz_m,$ the squared canonical norm is $(\det(g_{i\bar j}))^{-1}.$
Take $dd^c$ of the logarithm of the Gram determinant, then  it  gives the pullback of the Fubini--Study form, while $-dd^c$ of the logarithm of the squared canonical norm gives the canonical Chern form.
Hence
\begin{equation}\label{eq:plucker-curvature}
 G^*\omega_{FS}=c_1(K_M,h_{K_M}),
\end{equation}
where the canonical metric is induced by $g$ in \eqref{eq:associated-metric}.
Both forms descend from the covering since they are defined on $M.$

\subsection{Preliminary results}\label{sec43}

To apply the surface defect relation, we need a regular curve fiber on which the restricted Gauss--Pl\"ucker image has the same homogeneous ideal as the original image.
The following lemma also gives a complete conformal metric on that fiber.

\begin{lemma}\label{lem:dense-slice}
Let $X:M\to\R^n$ be a pluriharmonic immersion of a connected complex manifold $M$ of dimension $m,$ with complete associated metric $g$ and nonconstant Gauss--Pl\"ucker map $G.$
Let $\tau:\widetilde M\to M$ be the universal covering.
Then, there exist a holomorphic map $p:\widetilde M\to\C^{m-1}$ and a connected component $C$ of a nonempty regular fiber such that
$$
 \overline{\widetilde G(C)}^{\mathrm{Zar}}=\overline{G(M)}^{\mathrm{Zar}},
 \ \ \ \
 ds_*^2=\frac{ds_C^2}{\|dp_1\wedge\cdots\wedge dp_{m-1}\|_g^2}
 \ \text{is complete},
$$
where $\widetilde G=G\circ\tau$ and $ds_C^2$ is the induced metric of $g$ on $C.$
After the projective inclusion induced by $v\mapsto(v,iv)/\sqrt{2}$ from $\bigwedge^m\C^n\simeq\C^r$ into $\C^{2r}$ with $r=\binom{n}{m},$ the pullback of $\widetilde G|_C$ to the universal covering of $C$ is the generalized  Gauss map of a complete conformal minimal immersion into $\R^{2r}.$
\end{lemma}

\begin{proof}
For $m=1,$  set $p$ equal to the map to a point, $C=\widetilde M,$ and give the empty wedge norm one.
The closure and completeness claims then follow from the surjectivity of $\tau$ and the completeness of the lifted $g.$

We first construct the fiber for $m\geq2$ before treating the surface realization. 
Let $F:\widetilde M\to\C^n$ be the holomorphic lift of $X.$
As $dF$ has rank $m,$  we can choose  affine linear functions of $F$ giving local coordinates $(w,y_1,\ldots,y_{m-1})$ near a point.
By translating  and rescaling   these functions  and   restricting   the chart,   its image can be taken to be  $\Delta_2\times\Delta_2^{m-1},$ 
in which $\Delta_R=\{w\in\C:|w|<R\}.$
The coordinate functions themselves are defined on all of $\widetilde M,$ and $dw,dy_1,\ldots,dy_{m-1}$ are bounded under the metric $g.$
Put $W=\overline{G(M)}^{\mathrm{Zar}}.$
It is irreducible since the inverse images of its irreducible components are closed analytic subsets and a connected complex manifold cannot be covered by finitely  many  proper analytic subsets.
For  $d\geq1,$ we set $s_d=\dim I_d(W)$ and choose homogeneous polynomials $Q_{d,1},\ldots,Q_{d,s_d}$ whose classes form a basis of $I_d(W).$
In the coordinate  chart,  take the holomorphic lift $\xi=F_w\wedge F_{y_1}\wedge\cdots\wedge F_{y_{m-1}}$ of $\widetilde G.$  Set $h_{d,j}=Q_{d,j}(\xi).$
 If a linear combination  of  $h_{d,j}$ vanishes throughout the chart, then the corresponding polynomial pulls back to a holomorphic section of $\widetilde G^*\mathcal O(d)$  vanishing   on an open set.
The identity theorem extends the vanishing to all of $\widetilde M,$ and hence the polynomial vanishes on $W.$
Its class is zero, so the basis property makes all its coefficients zero.
Consequently the vectors $(h_{d,1}(x),\ldots,h_{d,s_d}(x)),$ as $x$ ranges over the chart, span $\C^{s_d}.$
Otherwise a nonzero linear functional annihilating their span would yield a dependence.
In particular,
$$
 \mathcal D_d(x_1,\ldots,x_{s_d})
   =\det\bigl(h_{d,j}(x_i)\bigr)_{1\leq i,j\leq s_d}
$$
is a holomorphic function on the product chart and is nonzero at some tuple.
Give the vector space of entire maps $\mathbf P=(P_1,\ldots,P_{m-1}):\C\to\C^{m-1}$ the Fr\'echet topology of uniform convergence on compact sets.
Its nonempty open subset
$$
 \mathcal U=\left\{\mathbf P:\sup_{|w|\leq1}\|\mathbf P(w)\|_\infty<\tfrac12\right\}
$$
is a Baire space.
For a given $d,$ let $\mathcal U_d$ consist of the maps in $\mathcal U$ for which $\mathcal D_d$ is nonzero at points of the form $(w_i,\mathbf P(w_i))$ with pairwise distinct $w_i\in\Delta_1.$
Nonvanishing at any fixed such tuple is open by continuity of evaluation, so $\mathcal U_d$ is open.
For density, fix $\mathbf P\in\mathcal U.$
The tuples $(w_i,\mathbf y_i)$ with distinct $w_i\in\Delta_1$ form a nonempty open subset of the product chart.
This subset contains a tuple at which $\mathcal D_d\ne0,$ by the identity theorem on the connected product chart.
Interpolate the vectors $\mathbf y_i$ at the distinct $w_i$ by a vector polynomial $\mathbf Q.$
For $\lambda\in\C$ set $\mathbf P_\lambda=(1-\lambda)\mathbf P+\lambda\mathbf Q.$
The set of $\lambda$ for which all $(w_i,\mathbf P_\lambda(w_i))$ lie in the chart is an open convex set containing $[0,1].$
On it the evaluated determinant is holomorphic in $\lambda$ and is nonzero at $\lambda=1.$
It is therefore nonzero at parameters arbitrarily close to $0.$
For those parameters sufficiently near $0,$ $\mathbf P_\lambda$ belongs to $\mathcal U,$ and $\mathbf P_\lambda\to\mathbf P$ locally uniformly.
This proves density.

By Baire's theorem, we choose a single $\mathbf P$ in $\bigcap_{d\geq1}\mathcal U_d.$
For each degree $d,$ fix  a witnessing tuple $(w_{d,1},\ldots,w_{d,s_d}).$
Define the global map $p=(p_1,\ldots,p_{m-1})$ by $p_j=y_j-P_j(w).$
For $\|\boldsymbol\zeta\|_\infty<1/2,$ the graph
$$
 \Sigma_{\boldsymbol\zeta}
 =\big\{(w,\mathbf P(w)+\boldsymbol\zeta):w\in\Delta_1\big\}
$$
lies in the chart and in $p^{-1}(\boldsymbol\zeta).$
For each $d,$ evaluating $\mathcal D_d$ at the shifted points
$$x_{d,i}(\boldsymbol\zeta)=\big(w_{d,i},\mathbf P(w_{d,i})+\boldsymbol\zeta\big)$$ gives a holomorphic function of $\boldsymbol\zeta$ that is nonzero at $0.$
Its zero set in the parameter polydisk has Lebesgue measure zero.
Using Sard's theorem,  the critical values of the global map $p$ also form a null set.
Choose $\boldsymbol\zeta$ outside the union of the critical values and these countably many determinant zero sets.
The nonempty connected graph $\Sigma_{\boldsymbol\zeta}$ then lies in one component $C$ of the regular fiber.
In particular, every $x_{d,i}(\boldsymbol\zeta)$ lies in this same component.

We verify the equality of  homogeneous ideals degree by degree.
Fix a positive integer $d$ and let $Q$ be homogeneous of degree $d$ and vanish at every point of $\widetilde G(C).$
Write $$[Q]=\sum_{j=1}^{s_d} c_j[Q_{d,j}]$$ in $I_d(W).$
Since $\widetilde G(C)\subset W,$ the polynomial $Q-\sum_j c_jQ_{d,j}$ vanishes there.
In particular, evaluating at the local lifts $\xi(x_{d,i}(\boldsymbol\zeta))$ gives
$$
 \sum_{j=1}^{s_d}h_{d,j}(x_{d,i}(\boldsymbol\zeta))c_j=0, \ \ \ \    1\leq i\leq s_d.
$$
The matrix of this system is invertible by the choice of $\boldsymbol\zeta.$
Therefore, all $c_j$ vanish and $Q$ vanishes on $W.$
Conversely, every equation of $W$ vanishes on $\widetilde G(C)$ by inclusion.
Constants give no further condition since $C$ is nonempty.
Thus, the two homogeneous ideals agree, which proves the asserted equality of Zariski closures.

Put $$\Theta=dp_1\wedge\cdots\wedge dp_{m-1}, \ \ \ \     L(w)=1+\sum_j|P_j'(w)|.$$
In $\bigwedge_j(dy_j-P_j'(w)dw),$ any term with two factors $dw$ is zero.
The term without $dw$ is bounded in norm.
The term with $dw$ in the $j$th factor has norm bounded by a constant times $|P_j'(w)|,$ since all $dw,dy_1,\ldots,dy_{m-1}$ are bounded.
Hence, $\|\Theta\|_g\leq A_0L(w)$ for some $A_0>0.$
For a real vector $v$ tangent to $C,$ the identities $dp_j(v)=0$ give $dy_j(v)=P_j'(w)dw(v).$
Again, by boundedness of the coordinate differentials, for some $B_0>0$ 
$$
 L(w)|dw(v)|=|dw(v)|+\sum_j |dy_j(v)|\leq B_0\|v\|_g.
$$
Combining these two estimates, it   yields  that $$|dw(v)|\leq A_0B_0\|v\|_{ds_*}$$ on $C.$
Let $\gamma:[0,T)\to C$ be locally piecewise smooth with finite $ds_*$-length $\ell_*.$
For every  $t<T,$ integration along the initial segment gives
$$
 |w(\gamma(t))|
 \leq |w(\gamma(0))|+\int_0^t |dw(\dot\gamma(s))|\,ds
 \leq |w(\gamma(0))|+A_0B_0\ell_*.
$$
Hence,  $w\circ\gamma$ lies in one closed bounded disk in $\C$ for the entire path.
Each $P_j'$ is continuous on that compact disk since $P_j$ is entire.
Consequently, $L(w\circ\gamma)$ and $\|\Theta\|_g$ are bounded along $\gamma,$ with bounds allowed to depend on the path.
Since $ds_C=\|\Theta\|_g\,ds_*,$ we obtain
$$
 \operatorname{length}_{ds_C}(\gamma)
 \leq \bigl(\sup_\gamma\|\Theta\|_g\bigr)\ell_*<\infty.
$$
The fiber is closed in $\widetilde M,$ and its connected component $C$ is closed as well.
A regular fiber is an embedded complex submanifold, and 
a Cauchy sequence for its induced distance is Cauchy in the ambient complete metric and has its limit in $C.$
Local submanifold coordinates give convergence also for the induced distance.
This proves completeness of $ds_C^2.$
The finite induced length implies that the tail of $\gamma$ is Cauchy, so it converges in $C$ as $t\to T.$
At the limit, $\Theta$ is nonzero, because $\boldsymbol\zeta$ is a regular value, and $ds_*^2$ is smooth and positive.
Every finite-length path for $ds_*^2$ therefore has an endpoint in $C.$
The divergent-path criterion for Riemannian completeness now gives completeness of $ds_*^2.$

For each $m,$ the curve $C$ is noncompact.
Indeed, if $C$ were compact, then every coordinate of the holomorphic map $F|_C$ would be constant, contradicting that $F$ is an immersion.
Its universal covering $\widehat C$ is therefore noncompact as well.
The local expression
$$
 \mathcal A=(F_{z_1}\wedge\cdots\wedge F_{z_m})\,dz_1\wedge\cdots\wedge dz_m
$$
defines a holomorphic section of $K_{\widetilde M}\otimes\bigwedge^m\C^n.$
By the Gram determinant computation for \eqref{eq:plucker-curvature}, it has squared norm $4^m$ under  the product metric.
Along $C,$ the conormal sequence and the frame $dp_1,\ldots,dp_{m-1}$ identify $K_C$ with $K_{\widetilde M}|_C$ by wedging with $\Theta,$ as in the proof of Theorem~\ref{thm:kahler}.
We apply the inverse of this isomorphism to the restriction of $\mathcal A$ as a bundle section.
Then, this gives a nowhere vanishing holomorphic $\bigwedge^m\C^n$-valued 1-form $\Phi=\phi(t)\,dt$ on $C.$
If $ds_*^2=\lambda_*^2|dt|^2,$ then the adjunction metric assigns squared norm $2/\lambda_*^2$ to $dt.$
Thus,  $\|\phi(t)\|^2=4^m\lambda_*^2/2,$ and $[\phi(t)]=\widetilde G|_C(t)$ since the adjunction isomorphism acts only on the canonical factor.

Choose the orthonormal exterior basis to identify $\bigwedge^m\C^n$ with $\C^r,$ and define $\iota(v)=(v,iv)/\sqrt{2}$ and $j=\PP(\iota).$
The map $\iota$ preserves Hermitian norms, and the complex bilinear Euclidean square of each $\iota(v)$ is zero.
Let $\sigma:\widehat C\to C$ be the universal covering.
Then, Integrate $\sigma^*(\iota\Phi)$ on $\widehat C$ to a holomorphic map $H$ into $\C^{2r}$ and set $Y_0=\operatorname{Re}H.$
In a lifted local coordinate the derivative of $H$ is a nonzero null vector.
Its real and imaginary parts are orthogonal and have equal Euclidean norm, so $Y_0$ is a conformal immersion.
The harmonicity of its components implies minimality by the mean curvature formula.
Its induced metric is
$$
 \tfrac12\|\iota(\phi)\|^2|dt|^2=4^{m-1}\sigma^*ds_*^2,
$$
which is complete.
As claimed, its projective Gauss map is $j\circ\widetilde G|_C\circ\sigma.$ 
When $g_X$ is Hermitian, we have $B(F_{z_i},F_{z_j})=4g_X^\C(\partial_{z_i},\partial_{z_j})=0.$
The bilinear square of the exterior product $F_{z_1}\wedge\cdots\wedge F_{z_m}$ is the determinant of these pairings, so it is zero as well.
In that case, $\phi(t)$ is already null in $\C^r.$  Integrating $\sigma^*\Phi$ gives the realization in $\R^r$ without the inclusion $j.$
\end{proof}

\subsection{Proof of Theorem~{\rm\ref{thm:hypersurface}} and consequences}\label{sec44}

We are now ready to establish the  $H$‑defect relation for Gauss--Pl\"ucker maps stated in Theorem~\ref{thm:hypersurface}. Our strategy relies on Lemma~\ref{lem:dense-slice}, which produces a complete regular curve fiber on the universal covering preserving the Zariski closure of the image of the Gauss--Pl\"ucker map. By the monotonicity property of the $H$‑defect under submanifold restriction, we reduce the higher‑dimensional problem to the one‑dimensional setting, in which we may apply Quang's truncated $H$‑defect estimate for the generalized Gauss maps of complete minimal surfaces. After proving Theorem~\ref{thm:hypersurface}, we derive its key consequence Corollary~\ref{cor:hyperplane}, which yields a rigidity flatness criterion when sufficiently many hyperplanes in general position are omitted.

\begin{proof}[Proof of Theorem~{\rm\ref{thm:hypersurface}}]
The inequality is immediate for $q\leq l$ since the individual defects are at most one and the right-hand side is at least $l+1.$
Indeed, we have $2l-k+1\geq l+1$ and $s\geq k+1.$
Here, the latter follows by taking $k+1$ independent linear forms on $V$ and multiplying them by a form of degree $d-1$ that does not vanish identically on $V.$

For $q>l,$ we let $C$ be the curve in Lemma~\ref{lem:dense-slice}, let $\sigma:\widehat C\to C$ be its universal covering, and let $j=\PP(\iota)$ be the projective inclusion constructed there.
Write $f=\widetilde G|_C\circ\sigma$ for the pullback to the covering curve and $\Gamma=j\circ f$ for the  generalized Gauss  map of the auxiliary complete minimal surface.
Again, let $\pi:\C^{2r}\to\C^r$ be a complex linear left inverse of $\iota,$ and  choose a homogeneous equation $Q_j$ for every $D_j.$
The homogeneous polynomial $Q_j\circ\pi$ defines a hypersurface $\widehat D_j$ of the same degree, and $j^*\widehat D_j=D_j$ as divisors.
In particular, $\widehat D_j$ do not contain $\Gamma(\widehat C),$ and they are in $l$-subgeneral position with respect to $j(V).$

The restriction along $j$ induces an isomorphism $I_d(j(V))\to I_d(V).$
Indeed, a polynomial in its kernel is zero on $j(V),$ and any polynomial on the original projective space extends homogeneously via $\pi.$
Thus, $H_{j(V)}(d)=s.$
A $d$-degree  equation of $\Gamma(\widehat C)$ restricts to an equation of $G(M),$ because the two maps $f$ and $G$ have the same Zariski closure using  Lemma \ref{lem:dense-slice} and  surjectivity of $\sigma.$
The nondegeneracy of $G$ makes the restricted equation zero on $V,$ which proves nondegeneracy of $\Gamma$ over $I_d(j(V)).$

By $\Gamma^*\widehat D_j=f^*D_j,$ both pullbacks give the same truncated divisor on $\widehat C.$
Since the map $\iota$ is a Hermitian isometry,  $j$ pulls back the Fubini--Study form to the original one.
Choosing the divisor metrics of curvature $(\deg D_j)\omega_{FS}$ in each ambient space makes their curvature pullbacks to $\widehat C$ equal.
Therefore, by Definition~\ref{def:defect}
 $$\delta_\Gamma^{H,[s-1]}(\widehat D_j)=\delta_f^{H,[s-1]}(D_j).$$
  The covering and restriction inequalities give $$\delta_G^{H,[s-1]}(D_j)\leq\delta_f^{H,[s-1]}(D_j).$$
Apply Quang's defect relation  \cite[Corollary~1.6]{Quang} for the generalized Gauss map $\Gamma$ of the complete minimal surface.
Its harmonic formulation agrees with Definition~\ref{def:defect}.
The dimension $k,$ position parameter $l,$ common degree parameter $d,$ and Hilbert function value $s$ are the same as for $G,$ so the bound is \eqref{eq:hypersurface}.
\end{proof}

Since  an omitted hypersurface contributes one to \eqref{eq:hypersurface}, 
 if the number of omitted hypersurfaces in $l$-subgeneral position with respect to a prescribed $V$ is greater than  the right-hand side, then 
the Gauss-Pl\"ucker map must be degenerate over $I_d(V).$
For hyperplanes, one can obtain a bound that is independent of the linear span of the Gauss--Pl\"ucker image.

\begin{corollary}\label{cor:hyperplane}
Let $X:M\to\R^n$ be a pluriharmonic immersion of a connected complex manifold of dimension $m,$ with complete associated metric $g.$
If its Gauss-Pl\"ucker map omits more than $(N+1)(N+2)/2$ hyperplanes in general position in $\PP^N$ with $N=\binom{n}{m}-1,$ then $X$ is totally geodesic and its image is an affine $2m$-plane.
\end{corollary}

\begin{proof}
Suppose that $G$ is nonconstant, and 
let $V\simeq\PP^r$ be the projective linear span of its image. Then, $G$ is nondegenerate over $I_1(V).$
The omitted hyperplanes are in $N$-subgeneral position with respect to $V.$
Since $d=1$ and $s=r+1,$ \eqref{eq:hypersurface} bounds their number by $(2N-r+1)(r+2)/2.$
For $1\leq r\leq N,$ this is at most $(N+1)(N+2)/2$ since the difference equals $(N-r)(N-r-1)/2.$
This contradiction forces $G$ to be constant, so the conclusion follows from the constant Gauss--Pl\"ucker case in Section~\ref{sec:plucker}.
\end{proof}

For  a weakly complete harmonic immersion in $\R^n$ with nonconstant generalized Gauss map,  set $k=\dim\langle G(M)\rangle.$
An ambient family of hyperplanes in general position is in $(n-1)$-subgeneral position with respect to $V=\langle G(M)\rangle\simeq\PP^k.$
Taking $d=1$ and $s=k+1$ in \eqref{eq:hypersurface} gives
$$
 \sum_{j=1}^q\delta_G^{H,[k]}(H_j)\leq(2n-k-1)\left(1+\frac{k}{2}\right)
$$
for hyperplanes $H_j$ that do not contain $G(M).$
It can be seen  that the truncation and the bound are  those of \cite[Theorem~1.4 and Definition~4.1]{LiuLi}.
Each omitted hyperplane contributes one, and the maximum of the right-hand side over $1\leq k\leq n-1$ is equal to $n(n+1)/2.$
This recovers the planar conclusion of \cite[Theorem~3.3]{ChenLiuRu}.
More generally, we  let $\mu_j\geq1$ be a lower bound for the multiplicities of a nonempty $G^*D_j,$ and write  $\mu_j=\infty$ if $G$ omits $D_j.$
Inserting the lower bounds $\max(0,1-(s-1)/\mu_j)$ in \eqref{eq:hypersurface} gives the corresponding global ramification inequality.

For an immersed harmonic surface in $\R^3,$ a unit vector $b$ defines a projective line $$H_b=\big\{[w]:b\cdot w=0\big\}.$$
Since the real and imaginary parts of $X_z$ span the real tangent plane, $G^{-1}(H_b)=\mathbf n^{-1}(\{b,-b\}),$ in which  $\mathbf n$ is the oriented unit normal.
If the normal of a weakly complete harmonic surface omits both points of each of seven antipodal pairs and any three of their representatives are linearly independent,  then the corresponding seven lines are omitted and in general position.
Corollary~\ref{cor:hyperplane} then gives planarity.
The relation with the normal map is discussed in \cite[Lemma~4.5]{ChenLiuRu}.

\begin{example}
Take the orthogonal product of two complete oriented nonflat minimal surfaces in $\R^3,$ where each  surface is equipped with the conformal structure induced by its metric.
With the product metric and complex structure, this gives a complete real K\"ahler minimal immersion into $\R^6.$
The Pl\"ucker line of the product is represented by $v_1\wedge v_2,$ where $v_i$ represents the Gauss line of the $i$th factor.
The two vectors lie in separate copies of $\C^3,$ and the subspace they generate by taking all such wedges is naturally $\C^3\otimes\C^3.$
So, the wedge construction  gives the Segre embedding on the two null conics.
Each factor has open Gauss--Pl\"ucker image in its conic, so the product is Zariski dense in the resulting surface $V.$
This is $\PP^1\times\PP^1$ embedded by $\mathcal O(2,2)$ in its linear span.
In particular, $H_V(1)=9.$
For hyperplanes in $2$-subgeneral position with respect to $V,$ we obtain  $b=k=2$ and the bound in \eqref{eq:hypersurface} is $9(1+8/2)=45$ at truncation level $8.$
\end{example}

\subsection{Proof of Theorem~{\rm\ref{thm:gauss}} and consequences}\label{sec45}

We finally  turn to the proof of the pointwise $H$‑defect  for the case where the Zariski closure of the Gauss--Pl\"ucker image is a projective curve stated in  Theorem~\ref{thm:gauss}. Applying  the global lifting property to the normalization of this image curve, we transfer the canonical-bundle curvature identity from the source manifold and invoke Theorem~\ref{thm:kahler} on an appropriately chosen complete regular curve fiber of the universal covering. Upon establishing Theorem~\ref{thm:gauss}, we further deduce its corollaries, including the counting constraint for omitted points (Corollary~\ref{cor:omission}) and a rigidity result for mappings into smooth conics (Corollary~\ref{cor:conic}).

\begin{proof}[Proof of Theorem~{\rm\ref{thm:gauss}}]
The curve $Z$ is irreducible.
Indeed, if the image were contained in a finite union of proper algebraic subsets of $Z,$ the analytic identity theorem on the connected source would place it in one of them.
The normalization is an isomorphism over the smooth locus of $Z,$ so there is a unique lift off $G^{-1}(\operatorname{Sing}Z).$
To extend it at a point of this analytic set, choose disjoint coordinate disks about the finitely many normalization points over its image.
By properness of $\nu,$ a sufficiently small neighborhood of that image has preimage contained in relatively compact subdisks.
Take a small coordinate ball whose image lies in that neighborhood.
The complement of $G^{-1}(\operatorname{Sing}Z)$ in the ball is connected.
Indeed, the complex line through any two points of the complement meets the ball in a disk and meets the analytic set in a discrete subset of that disk.
The punctured line disk is path connected and joins the two points.
The lift thus maps the complement into a single normalization disk, where its coordinate is bounded.
The removable singularities theorem extends that coordinate across the analytic subset.
Because its values on the complement lie in a relatively compact subdisk, the extension stays in the normalization disk.
The equality with $G$ after composition with $\nu$ extends by continuity.
Uniqueness follows from agreement on the dense smooth-image locus.
This proves that $f$ is globally defined.

View $\nu$ also as the composite map to the Pl\"ucker projective space.
The smooth form $\nu^*\omega_{FS}$ has integral $d,$ since it is the curvature of $\nu^*\mathcal O_Z(1).$
The difference $\nu^*\omega_{FS}-d\omega$ has integral zero, so it is $dd^c\varphi$ for a smooth function $\varphi$ on $Y.$
As $G=\nu\circ f,$ the global curvature identity \eqref{eq:plucker-curvature} becomes
$$
 c_1(K_M,h_{K_M})=d\,f^*\omega+dd^c(\varphi\circ f).
$$
We carry this identity to the complete universal covering of $M,$ where the holomorphic lift $F$ is defined.
Write $\widetilde f=f\circ\tau.$

For $m\geq2,$ choose $x\in\widetilde M$ and $v\in T^{1,0}_x\widetilde M$ with $d\widetilde f_x(v)\ne0.$
The map $dF_x:T_x^{1,0}\widetilde M\to\C^n$ is injective.
Choose a linear isomorphism from $dF_x(T_x^{1,0}\widetilde M)/\C dF_x(v)$ to $\C^{m-1}$ and extend its composition with the quotient projection to a linear map $\Lambda:\C^n\to\C^{m-1}.$
Then $p=\Lambda F$ has rank $m-1$ at $x$ and $\ker dp_x=\C v.$
In a sufficiently small neighborhood $U$ of $x,$ the rank remains $m-1$ and $d\widetilde f_y$ is nonzero on the line $\ker dp_y$ for every $y\in U.$
The image $p(U)$ is open by the holomorphic submersion theorem.
By Sard's theorem, it contains a regular value of the global map $p.$
A component $C$ of that fiber meeting $U$ is a closed complex curve, and $\widetilde f|_C$ is nonconstant since its differential is nonzero at a point in $U.$
For $m=1,$ take $p$ to be the map to a point and $C=\widetilde M.$

For $m\geq2,$ the components of $dp$ have bounded norm in the metric $g$ of \eqref{eq:associated-metric}, since $p=\Lambda F$ and $\|dF(v)\|^2=2g(v,v).$
The norm of their wedge is therefore bounded as well.
For $m=1,$ the empty wedge has norm one.
Also, $u=\varphi\circ\widetilde f$ is bounded, since $Y$ is compact.
Thus the product of $e^u$ and the squared exterior differential of $p$ is bounded on $C,$ as required in Theorem~\ref{thm:kahler}.
That theorem gives $\sum_j\delta_{\widetilde f}^H(a_j)\leq d+2-2h.$
The covering inequality gives $\delta_f^H(a_j)\leq\delta_{\widetilde f}^H(a_j)$ for each $j,$ which proves \eqref{eq:main}.
\end{proof}

Under the hypotheses of Theorem~\ref{thm:gauss}, let $\pi:Y\to\PP^1$ be a nonconstant holomorphic map of degree $e.$
For $\pi\circ\widetilde f,$ the canonical curvature identity holds with coefficient $d/e$ and potential $\varphi\circ\widetilde f+(d/e)\psi\circ\widetilde f,$ where $\psi$ is the function in the proof of Proposition~\ref{prop:curve}.
This potential is bounded and $\pi\circ\widetilde f$ is nonconstant on the same fiber $C.$
Thus, Theorem~\ref{thm:kahler} and the covering inequality give
\begin{equation}\label{eq:projected-bound}
 \sum_{b\in B}\delta_{\pi\circ f}^H(b)\leq 2+d/e
\end{equation}
for every finite set $B\subset\PP^1.$
If a finite sum in \eqref{eq:main} attains the bound, the argument of Corollary~\ref{cor:projection-equality}, using \eqref{eq:finite-projection} and this projected upper bound, gives \eqref{eq:projected-equality} for the normalization lift $f.$

\begin{corollary}\label{cor:omission}
Under the hypotheses of Theorem~\ref{thm:gauss}, let $A$ be a finite subset of $Z$ omitted by $G.$
Then
$$
 \sum_{a\in A}\#\nu^{-1}(a)\leq d+2-2h.
$$
In particular, $f$ is surjective onto $Y$ and $G$ is surjective onto $Z$ if $d=2h-2.$
No such nonconstant Gauss map exists if $d<2h-2.$
\end{corollary}

\begin{proof}
If $G$ omits $a,$ then $f$ omits every point of $\nu^{-1}(a).$
Applying \eqref{eq:main} to the finite set $\nu^{-1}(A),$ whose points all have $H$-defect one, gives the branch count.
If $d=2h-2,$ then \eqref{eq:main} applied to a single point of $Y$ gives defect zero, so $f$ is surjective and hence so is $G.$
If $d<2h-2,$ \eqref{eq:main} contradicts the nonnegativity of the defects.
\end{proof}

\begin{corollary}\label{cor:conic}
Let $X:M\to\R^n$ be a pluriharmonic immersion of a connected complex manifold of dimension $m,$ with complete associated metric $g.$
Suppose its Gauss--Pl\"ucker map takes values in a fixed smooth conic.
If that map omits five points of the conic, then $X$ is totally geodesic and its image is an affine $2m$-plane.
If $G$ is nonconstant, then the sum of its point $H$-defects over any finite set of distinct points of the conic is at most four.
\end{corollary}

\begin{proof}
A nonconstant map into the conic is Zariski dense in it.
In Theorem~\ref{thm:gauss}, we then have $d=2$ and $h=0.$
If five points are omitted, then \eqref{eq:main} forces the Gauss--Pl\"ucker map to be constant.
The conclusion follows from the constant Gauss--Pl\"ucker case in Section~\ref{sec:plucker}.
\end{proof}

\subsection{Sharpness of the main results}\label{sec:sharpness}

We  address the sharpness of our main $H$-defect relation results by constructing an explicit example achieving the $H$‑defect bounds from Theorems~\ref{thm:hypersurface} and \ref{thm:gauss}. These examples are built from complete conformal minimal surfaces whose generalized Gauss maps take prescribed omitted point sets, and they extend to higher‑dimensional pluriharmonic immersions via product constructions. In particular, we verify the point‑defect equality condition for the normalization lift and illustrate the counting bound for singular image curves.
The following Proposition \ref{prop:sharp}  shows that the $H$-defect bound  in Theorem~\ref{thm:gauss}  is sharp, and it also attains the corresponding equality in
 Theorem~\ref{thm:hypersurface} in the curve-image case. 

For a surface in $\R^n,$ write
$$
 Q_{n-2}=\big\{[v]\in\PP^{n-1}:B(v,v)=0\big\}.
$$
The following construction also applies to a singular image curve by first taking its normalization.

\begin{proposition}\label{prop:sharp}
Let $\iota:Y\to Q_{n-2}$ be a nonconstant holomorphic map from a compact connected Riemann surface $Y$ of genus $h.$  Let $L=\iota^*\mathcal O(1),$  $d=\deg L$
and $b=d+2-2h$ with  $b\geq0.$
Let $P$ be a finite subset of $Y$ with $1\leq\#P\leq b,$ or take $P=\varnothing$ when $h\geq1.$
There is a complete conformal minimal immersion in $\R^n$ whose generalized Gauss map is $\iota\circ u,$ where $u$ is the universal covering  of $Y\setminus P$ followed by inclusion into $Y.$
The point $H$-defect $\delta_u^H(a)$ is one for $a\in P$ and zero for $a\notin P.$
For any nonconstant holomorphic map $\pi:Y\to\PP^1$ of degree $e$ and any $c\in\PP^1,$ we have 
$$
 \delta_{\pi\circ u}^H(c)=1-\frac{\#(\pi^{-1}(c)\setminus P)}{e}.
$$
If $\iota$ is the normalization of its image and $\#P=b,$ then the total point $H$-defect attains the bound \eqref{eq:main}.
\end{proposition}

\begin{proof}
 Suppose first that $P$ is nonempty or  $b=0.$
Choose an effective divisor $E$ of degree $b$ with support exactly $P.$
This is possible under the hypotheses and includes $E=0$ when $b=0.$
The line bundle $K_Y(E)\otimes L^{-1}$ has degree $(2h-2)+b-d=0.$
To begin with any smooth Hermitian metric, its curvature has integral zero and is equal to $dd^c$ of a smooth function by   $dd^c$-Poisson equation.
Rescaling the metric by the exponential of that function makes its curvature zero.
The Chern connection is thus flat and unitary.
On the universal covering $\Sigma$ of $Y\setminus P,$ parallel transport gives a nowhere-zero unit section $\tau$ of the pullback line bundle.
It is holomorphic since  the $(0,1)$ part of the Chern connection is the holomorphic structure operator. 

Let $s_1,\ldots,s_n$ be the pullbacks to $Y$ of  projective coordinate sections of $\mathcal O_{\PP^{n-1}}(1).$
The vector
$$
 \Phi=(\tau u^*s_1,\ldots,\tau u^*s_n)
$$
takes values in $\C^n\otimes u^*K_Y(E).$
On $Y\setminus P,$ the canonical section of $\mathcal O_Y(E)$ identifies $K_Y(E)$ with $K_Y,$ and the unramified covering identifies $u^*K_Y$ with $K_\Sigma.$
Hence, $\Phi$ is a holomorphic $\C^n$-valued 1-form on $\Sigma.$
Since the coordinate sections have no common zero and $\tau$ is nowhere zero,  we see that the projective coefficient of $\Phi$ is $\iota\circ u.$
In particular, $\Phi$ never vanishes and satisfies $B(\Phi,\Phi)=0$ by the equation of $Q_{n-2}.$
Integration on the simply connected covering gives a holomorphic null immersion $F.$
The real part $X_0=\operatorname{Re}F$ is a conformal minimal immersion with generalized  Gauss map $\iota\circ u.$

Since local parallel unit frames on $Y$ differ by constant phases, 
 the local norms define a length element on $Y\setminus P$ whose pullback is $\|\phi(t)\||dt|$ in a local expression $\Phi=\phi(t)\,dt.$
To see its behavior at an end, we fix $x\in P$ of multiplicity $\ell$ in $E,$ and take a local coordinate $t$ vanishing at $x$ and a local frame $\ell_0$ of $L.$
Write $s_i=q_i\ell_0.$
A local parallel frame of $K_Y(E)\otimes L^{-1}$ equals $a(t)t^{-\ell}dt\otimes\ell_0^{-1}$ with $a$ holomorphic and nowhere zero through $x.$
The resulting length element is $$|a(t)|\left(\sum_{i=1}^n|q_i(t)|^2\right)^{1/2}|dt|/|t|^\ell.$$
The coefficient in front of $|dt|/|t|^\ell$ is bounded above and away from zero near $x,$ since the $q_i$ have no common zero.
Write $r=|t|,$ the end length is bounded below by a positive constant times the integral of $|dr|/r^\ell.$
This integral diverges along any path approaching $x$ due to  $\ell\geq1.$
Because  $Y$ is compact, a divergent path in $Y\setminus P$ eventually lies in one of the disjoint punctured coordinate disks and approaches its puncture.
The length estimate therefore proves completeness on $Y\setminus P.$
If $P$ is empty, then the metric is smooth and positive on the compact curve, so it is again complete.
Completeness lifts to $\Sigma,$ and the induced metric of $X_0$ is a constant multiple of this lift.

Now, suppose that $P=\varnothing$ and $b>0.$
Let $u:\Sigma\to Y$ be the universal covering map.
We first choose a smooth positive form $\omega$ on $Y$ of integral one and a complete conformal metric $\lambda^2|dt|^2$ in a global coordinate $t$ on $\Sigma$ such that
$
 dd^c\log\lambda^2=d\,u^*\omega.
$
If $h\geq2,$ take $\omega$ to be the area form of the metric of curvature $-1$ on $Y$ divided by $2\pi(2h-2).$
On $\Sigma=\Delta,$ write $\lambda_{\mathrm{hyp}}^2|dt|^2$ for the lift of the hyperbolic metric, so that $$\lambda_{\mathrm{hyp}}^2=4/(1-|t|^2)^2.$$
Set $$\lambda^2=\big(\lambda_{\mathrm{hyp}}^2\big)^{d/(2h-2)}.$$
The curvature of $\lambda_{\mathrm{hyp}}^2|dt|^2$ gives the required $dd^c$ identity, and the exponent is at least one since  $b\geq0,$ so the new metric dominates the complete hyperbolic metric.
If $h=1,$ take $\omega$ from a flat metric on $Y$ and identify $\Sigma$ with $\C.$
In a flat coordinate $t,$ the form $d\,u^*\omega$ is $A\,dd^c|t|^2$ for some $A>0.$
Set $\lambda^2=e^{A|t|^2},$ which gives the required identity and a complete metric.

Since $\iota^*\omega_{FS}$ has integral $d$ on $Y,$ there is a smooth real function $\varphi$ on $Y$ with $\iota^*\omega_{FS}=d\omega+dd^c\varphi.$
Choose a global reduced representation $\xi$ of $\iota\circ u$ on $\Sigma,$ as in Section~\ref{sec:defects}.
Then $$dd^c\log\|\xi\|^2=u^*\iota^*\omega_{FS},$$ which yields that   $$\log\lambda^2+\varphi\circ u-\log\|\xi\|^2$$ is harmonic.
Since $\Sigma$ is simply connected, there exists  a nowhere-zero holomorphic function $a$ on $\Sigma$ with
$$
 |a|^2\|\xi\|^2=e^{\varphi\circ u}\lambda^2.
$$
The form $\Phi=a\xi\,dt$ is nowhere zero and null, with projective coefficient $\iota\circ u.$
It integrates to a holomorphic map whose real part $X_0$ is a conformal minimal immersion with that generalized  Gauss map.
Its induced metric is $2^{-1} e^{\varphi\circ u}\lambda^2|dt|^2,$ which is complete since $\varphi$ is bounded on $Y.$

To compute the defects, put $$p=\#P, \ \ \ \     \rho=2h-2+p, \ \ \ \    P_{\red}=\sum_{a\in P}a.$$
The line bundle $K_Y(P_{\red})$ has degree $\rho,$ and 
by solving the Green-type $dd^c$-equation,  it admits a smooth Hermitian metric of curvature $\rho\omega,$ with $\omega$ a smooth positive form of integral one on $Y.$
On $Y\setminus P,$ we identify this bundle with the canonical bundle through  the canonical section of $\mathcal O_Y(P_{\red}).$
Near a puncture $t=0,$ the squared canonical norm of $dt$ is then $|t|^2$ times a smooth positive function, since $dt/t$ is a local frame of $K_Y(P_{\red}).$
Clearly, the corresponding conformal metric is comparable to $|dt|^2/|t|^2$ at every puncture and is smooth and positive elsewhere, so it is complete.
If $P=\varnothing,$ it is a smooth positive metric on the compact surface $Y.$
It lifts to a complete metric on $\Sigma$ of canonical curvature $\rho u^*\omega.$
Proposition~\ref{prop:curve} bounds every finite sum of $H$-defects of $u$ by $\rho+2-2h=p.$
The omitted points already contribute $p,$ and so the defect at each point of $Y\setminus P$ is zero.
For the same metric, Corollary~\ref{cor:projection-equality} with $m=1$ gives the formula for $\delta_{\pi\circ u}^H(c)$ using 
$$\sum_{a\in\pi^{-1}(c)}\delta_u^H(a)=\#(\pi^{-1}(c)\cap P).$$
For $P=\varnothing,$ the equality hypothesis of that corollary is attained by taking any one point of $Y.$
If $\iota$ is the normalization of its image, then $u$ is the normalization lift of the constructed generalized Gauss map in Theorem~\ref{thm:gauss}.
For $\#P=b,$ its total point $H$-defect is $b,$ thus the equality holds in \eqref{eq:main}.
\end{proof}

For the higher-dimensional examples, we choose $\iota$ in Proposition~\ref{prop:sharp} to be the normalization of its image.
For any $m\geq2,$ we take the orthogonal product of the resulting $X_0$ with the identity on the Euclidean factor $\C^{m-1}\simeq\R^{2m-2}.$
This is a complete real K\"ahler minimal immersion into $\R^{n+2m-2}$ and 
its Gauss--Pl\"ucker map is the map of $X_0$ followed by the projective linear embedding that wedges with the fixed exterior product of the complex tangent directions of  Euclidean factor.
This embedding preserves the degree and the normalization of the curve.
The normalization lift on the product is $u$ composed with the projection to $\Sigma.$
Pullback by that projection preserves the admissible coefficients, since pulling back the point divisor gives the product of its inverse image with the Euclidean factor and preserves multiplicities.
The defects on the product are therefore at least those of $u.$
Restriction to $\Sigma\times\{0\}$ gives the reverse inequality by \eqref{eq:restriction}.
Thus, the point $H$-defects are one at the prescribed omitted points and zero elsewhere in every complex dimension, and the bound is attained when $\#P=b.$
For the standard null conic, this gives examples whose Gauss--Pl\"ucker maps omit any four prescribed points on the corresponding conic.
When  $m=1,$ these points correspond to four directions of the usual  Gauss map, and this is the four-puncture construction discussed in \cite{KKM} in connection with pseudo-algebraic minimal surfaces.

More generally, let $Z\subset Q_{n-2}$ be an irreducible projective curve with normalization $\nu:Y\to Z$ and $b=\deg\nu^*\mathcal O_Z(1)+2-2h,$ where $h$ is the genus of $Y.$
If $A\subset Z$ is a nonempty finite set with $$\sum_{a\in A}\#\nu^{-1}(a)\leq b,$$ then apply Proposition~\ref{prop:sharp} to the normalization with $P=\nu^{-1}(A).$
The resulting Gauss--Pl\"ucker  map omits exactly $A$ as a map into $Z.$
This realizes the branch count in Corollary~\ref{cor:omission} for every prescribed omission set satisfying that inequality.

\begin{example}
A nodal plane cubic in the null quadric gives a simple instance of the branch count in Corollary~\ref{cor:omission}.
Indeed, $Q_4\subset\PP^5$ contains the plane spanned by $e_1+i e_2,$ $e_3+i e_4$ and $e_5+i e_6,$ where the $e_j$ are the standard basis vectors of $\C^6.$
In this plane,  take the cubic $y^2z=x^2(x+z).$
Its normalization has genus zero: on the locus $xz\ne0,$ the parameter $t=y/x$ gives $x/z=t^2-1$ and $y/z=t(t^2-1).$
Note that the  node $[0:0:1]$ has two normalization points, which correspond to $t=1$ and $t=-1.$
 Then, the Pl\"ucker degree is three and the $H$-defect bound on the normalization is five.
Proposition~\ref{prop:sharp} realizes a complete minimal surface in $\R^6,$ whose generalized Gauss map omits the node and any three prescribed smooth points of the cubic.
These four omitted image points account for five omitted points on the normalization.
\end{example}

\end{document}